\documentclass[10pt,reqno]{amsart}
\usepackage{amssymb,mathtools,cite}
\usepackage{hyperref}

\hypersetup{
  colorlinks=false,
  pdfborder={0 0 1},
  citebordercolor={1 0 0},
  urlbordercolor={1 0 0},
  filebordercolor={1 0 0},
  linkbordercolor={0 1 0},
  pdftitle={Correspondence colourings of dense random graphs},
  pdfauthor={Meng Chen, Ruifang Liu, Zhifei Yan}}

\newtheorem{theorem}{Theorem}[section]
\newtheorem{corollary}[theorem]{Corollary}
\newtheorem{proposition}[theorem]{Proposition}
\newtheorem{lemma}[theorem]{Lemma}
\newcommand{\E}{\mathbb E}
\renewcommand{\Pr}{\mathbb P}
\newcommand{\DP}{\mathrm{DP}}
\newcommand{\ch}{\operatorname{ch}}
\newcommand{\ind}{\mathbf 1}

\renewcommand{\le}{\leqslant}
\renewcommand{\ge}{\geqslant}

\title{Correspondence colourings of dense random graphs}

\author{Meng Chen}
\address{School of Mathematics and Statistics, Zhengzhou University,
Zhengzhou, Henan 450001, China}
\email{cm4234635@163.com}

\author{Ruifang Liu}
\address{School of Mathematics and Statistics, Zhengzhou University,
Zhengzhou, Henan 450001, China}
\email{rfliu@zzu.edu.cn}

\author{Zhifei Yan}
\address{ECOPRO, Institute for Basic Science, 55 Expo-ro, Yuseong-gu,
Daejeon, 34126, Republic of Korea}
\email{zhifeiyan@ibs.re.kr}
\date{}

\begin{document}

\begin{abstract}
Correspondence colouring generalises list colouring by allowing the
pairs of conflicting colours to be specified by a matching on each
edge. The correspondence chromatic number $\chi_{\DP}(G)$ is the least
list size that guarantees a colouring for every such assignment.
We prove that, for every fixed $0<p<1$,
with high probability,
$$\chi_{\DP}(G(n,p))=\Theta\left(\frac{n}{\log n}\right).$$
This confirms a conjecture of Dvo\v r\'ak and Yepremyan, who proved an upper bound of $O(n/\sqrt{\log n})$. In particular, the correspondence chromatic number of $G(n,p)$ is typically at most its Hadwiger number.
\end{abstract}

\maketitle

\section{Introduction}

How many colours do we need to colour a typical graph on $n$
vertices? For the binomial random graph $G(n,p)$, a classical
theorem of Bollob\'as~\cite{Bollobas} states that for every fixed
$p\in(0,1)$, with high probability,
\[
 \chi(G(n,p))=(1+o(1))\frac{n}{2\log_{1/(1-p)}n}.
\]
Here $G(n,p)$ is the graph on $[n]$ whose edges are chosen
independently with probability $p$, and an event holds \emph{with
high probability} if its probability is $1-o(1)$.

Suppose now that each vertex has its own list of colours. The least
list size that guarantees a proper colouring, however the lists
are chosen, is the \emph{choice number} $\ch(G)$. Perhaps
surprisingly, for every fixed $p\in(0,1)$, with high probability,
\[
 \ch(G(n,p))=(1+o(1))\chi(G(n,p)).
\]
For $p=1/2$ this follows from an argument of Kahn, given by
Alon~\cite{Alon}. As observed by
Krivelevich~\cite{Krivelevich}, the same argument works for every
fixed $p\in(0,1)$. Very recently, Wang and Zeng~\cite{WZ} proved
this asymptotic equality throughout $np\to\infty$, resolving a
conjecture of Alon, Krivelevich and Sudakov~\cite{AKS}.

Ordinary colouring and list colouring share a simple property.
If we use red at a vertex, the only colour we rule out at
any of its neighbours is red. What happens if the forbidden colour
can vary from one neighbour to the next?

This is the idea behind \emph{correspondence colouring},
introduced by Dvo\v r\'ak and Postle~\cite{DP}. Give each vertex $v$
of $G$ a list $L(v)$, taking the lists to be disjoint, and for each
edge $uv$ choose a matching between $L(u)$ and $L(v)$. We call two
colours \emph{conflicting} if they are matched. A correspondence
colouring chooses one colour from each list so that no two chosen
colours conflict. Equivalently, if $H$ is the graph on
$\bigcup_v L(v)$ formed by the matchings, then we seek an independent
set in $H$ meeting each list exactly once. We call $H$ the
\emph{cover} of $G$.

The \emph{correspondence chromatic number} $\chi_{\DP}(G)$ is the
least $k$ for which every such assignment with lists of size $k$
admits a colouring. Matching copies of the same colour along each
edge gives list colouring, so
\[
                 \chi(G)\le\ch(G)\le\chi_{\DP}(G).
\]
In view of these two asymptotic estimates, it is natural to ask
whether the correspondence chromatic number is also of order
$n/\log n$ on a dense random graph.

Lists of this size suffice in two cases. The first is when equal
colours are matched. The second is when the matchings are random:
Dvo\v r\'ak and Yepremyan~\cite[Theorem~1.3]{DY} showed that
for independent uniform perfect matchings, lists of size $O(n/\log n)$
suffice with high probability even for the complete graph.
Bernshteyn, Dominik, Kaul and Mudrock~\cite{BDKM} later proved a sharp threshold for
colourability of random covers of sufficiently dense graphs.

The difficulty is that the matchings may be chosen with full
knowledge of the random graph. In this setting Dvo\v r\'ak and
Yepremyan~\cite[Theorem~1.1]{DY} proved that, for every fixed
$p\in(0,1)$, with high probability,
$\chi_{\DP}(G(n,p))=O\left({n}/{\sqrt{\log n}}\right).$
They conjectured that the factor of $\sqrt{\log n}$ separating this
bound from the ordinary chromatic number could be removed. We prove their conjecture.

\begin{theorem}\label{thm:main}
For every fixed $p\in(0,1)$, with high probability,
\[
             \chi_{\DP}(G(n,p))=\Theta\left(\frac{n}{\log n}\right).
\]
\end{theorem}

The lower bound follows from Bollob\'as's theorem and
$\chi(G)\le\chi_{\DP}(G)$. Our task is to prove the upper bound. Our proof uses an entropy-based weighting procedure inspired by \cite{OAI}. The main difficulty here is to control the evolution of the weights uniformly over all covers of the random graph. We use non-edges to compensate for the losses caused by edges, and obtain the required uniform estimates by approximating graph-dependent coefficients with a small family of deterministic matrices. We give a more detailed explanation in Section~\ref{sec:overview}.

We also obtain a result on complete minors. Write $h(G)$ for
the largest $t$ such that $G$ contains $K_t$ as a minor. Hadwiger's
conjecture asserts that $\chi(G)\le h(G)$ for every graph $G$.
In a recent preprint, OpenAI~\cite{OAIHadwiger} constructs
counterexamples to this conjecture, which also violate the stronger
inequality $\chi_{\DP}(G)\le h(G)$.
The linear Hadwiger conjecture, $\chi(G)=O(h(G))$, was recently
proved by Norin and Steiner~\cite{NS}, and its list-colouring
analogue has also been established~\cite{OPW}.
However, whether $\chi_{\DP}(G)=O(h(G))$ remains open; the classical
bound $\chi_{\DP}(G)=O(h(G)\sqrt{\log h(G)})$ follows from the
results of Kostochka and Thomason~\cite{Kostochka,Thomason}.

For random graphs, a theorem of Bollob\'as, Catlin and Erd\H{o}s~\cite{BCE}
states that, for fixed $p\in(0,1)$, with high probability,
\[
              h(G(n,p))=(1+o(1))\frac{n}{\sqrt{\log_{1/(1-p)}n}}.
\]
Together with Theorem~\ref{thm:main}, we prove that $G(n,p)$ typically holds the correspondence version of Hadwiger conjecture.

\begin{corollary}
For every fixed $p\in(0,1)$, with high probability,
\[
                       \chi_{\DP}(G(n,p))\le h(G(n,p)).
\]
\end{corollary}


\section{Proof overview}\label{sec:overview}

Fix $p\in(0,1)$ and let $k=\lceil Cn/\log n\rceil$ for large $C=C(p)$.
We show that, with high probability, every cover $H$ of $G=G(n,p)$
with $k$ colours per list has an \emph{independent transversal}, an
independent set meeting each list exactly once. We choose colours one
at a time, deleting their lists and ruling out their neighbours in $H$.
Since each choice can rule out a colour in every remaining list and
$k=o(n)$, we need to make sure no list runs out of colours.

In Section~\ref{sec:proof}, we start with weight $1/k$ on every colour
and keep the weights of ruled-out colours at zero. We associate with
each list a score $Q_v$: its entropy minus a weighted sum of conflicts
with other lists. The entropy favours weights spread over many colours,
while subtracting the conflict term allows us to use a gain that is
crucial to the proof: deleting a list removes conflicts and can thus
compensate for a loss of entropy. A sufficiently high score guarantees
an available colour, so we use the potential
\[
                 \Phi=\sum_{v\text{ uncoloured}}e^{-\lambda Q_v}.
\]
If one list contributes a large share of $\Phi$, we colour its vertex
greedily, using the removal of that term to pay for the losses at other
lists. Otherwise we choose a colour with probability proportional to
its weight. Proposition~\ref{prop:step} gives lower bounds on the new
scores with small fluctuations and small total positive expected loss.
This allows us to keep $\Phi$ from increasing and finish the colouring.

How should we update the weights after choosing a colour $z$?
In Section~\ref{sec:step}, we set the weights of its neighbours to zero,
increase a few other weights, and normalise to preserve each weight in
expectation before discarding large weights. Lemma~\ref{lem:variation}
gives admissible weights and lower bounds on the new scores that are
close to the old ones. However, concavity leads to a loss of entropy,
and the weights of conflicting colours may become positively correlated
when both can be ruled out by the same choice. Lemma~\ref{lem:loss}
uses the gain from deleting a list to offset the entropy loss, leaving
a sum of pairwise contributions to be controlled.

In Section~\ref{sec:adjustment}, we use non-edges of $G$ to compensate
for these remaining losses. If $i$ and $z$ belong to distinct non-adjacent
vertices, choosing $z$ rules out their common neighbours in $H$, and we
may benefit from increasing the weight of $i$. These increases interact,
but Lemma~\ref{lem:minimisation} makes the choices consistent by
minimising a quadratic function and shows that increases require common
neighbours of large total weight. Distributing the resulting
contributions among common neighbours gives weighted sums over
neighbourhoods in $H$. By the matching property, these are sums over
distinct vertices of $G$, with signs $1$ on edges and $-p/(1-p)$ on
non-edges. Lemma~\ref{lem:uniform} bounds these sums, completing the proof
of Proposition~\ref{prop:step}.

The signs have mean zero, but the coefficients may depend on the entire
random graph. The idea in Section~\ref{sec:random} is to approximate
these coefficients without enumerating the covers.
Lemma~\ref{lem:samples} expresses the quantities determining them as
expectations of matrices obtained by sampling a single list. The
sparsity of the increases allows us to record each matrix using
relatively little information. Averaging such matrices gives
approximations from a small family independent of $G$
(Lemma~\ref{lem:approximation}). Concentration and a union bound,
followed by sampling rows and columns, then give
Lemma~\ref{lem:uniform} simultaneously for all covers and all steps.

\section{The colouring procedure}\label{sec:proof}

We first reduce the proof to controlling the scores after colouring
one vertex. Fix $p\in(0,1)$. All logarithms are natural and implicit
constants may depend on $p$. Write $t_+=\max\{t,0\}$. Set
\[
 R=n^{1/100}\qquad\text{and}\qquad
 k=\left\lceil\frac{100n}{(1-p)\log R}\right\rceil.
\]
We take $n$ sufficiently large, so that $1/k<R/n$ and $k\le n$.

\subsection{The one-step proposition}
Given a partial colouring, let $T$ be the set of uncoloured vertices.
Restrict $H$ to their lists, setting $L(v)=\emptyset$ for $v\notin T$.
Write $A$ for its adjacency matrix and $\pi(i)=v$ for $i\in L(v)$.
The matching property gives
\[
 |N_H(i)\cap L(v)|\le1\qquad\text{for every colour $i$ and vertex $v$.}
\]

Call weights on the remaining colours \emph{admissible} if they lie
in $[0,R/n]$ and every colour conflicting with an earlier choice has
weight zero. Write
\[
 W_v=\sum_{i\in L(v)}w_i,\qquad
 S=\sum_{v\in T}W_v=\sum_{i\in V(H)}w_i.
\]
To control the weights, we use the entropy function (cf.~\cite[Section~4]{OAI})
\[
 q(t)=\frac{t\log(R/(nt))}{\log(kR/n)}\quad(t>0),\qquad q(0)=0.
\]
It satisfies $q(1/k)=1/k$ and $0\le q(t)\le R/n$ on $[0,R/n]$.

To compare the loss of entropy with the removal of conflicts, set
\[
 Q_v=\sum_{i\in L(v)}\left(q(w_i)-\frac{k}{8n}\sum_{j\in N_H(i)}w_iw_j\right).
\]
Initially $w_i=1/k$ for all colours $i$, so $Q_v\ge7/8$ by the
matching property. Since $q(t)-t\le1/(ek\log(kR/n))$, we have
\[
 W_v\ge Q_v-\frac1{e\log(kR/n)}.
\]
In particular $Q_v\ge5/8$ implies $W_v\ge1/2$.

We use scores $\widehat Q_v$ even for the deleted list, so that the
sum always runs over the same lists.

\begin{proposition}\label{prop:step}
With high probability over the choice of $G=G(n,p)$, the following
holds simultaneously for every cover with lists of size $k$, every partial
correspondence colouring with $T\ne\emptyset$, and all admissible
weights with $Q_v\ge5/8$ for every $v\in T$.
Choose $Z$ among the colours of positive weight with
$$\Pr(Z=z)=w_z/S$$ and colour $u=\pi(Z)$ with $Z$.
All probabilities and expectations in this step are over the choice
of $Z$ only.
There exist scores $(\widehat Q_v)_{v\in T}$, determined by $Z$, such that
\begin{enumerate}
 \item[\textup{(i)}] for every possible choice $Z=z$, there are
 admissible weights with scores $Q'_v\ge\widehat Q_v$ for all
 $v\in T\setminus\{u\}$,
 \item[\textup{(ii)}] for every possible choice $Z=z$ and every
 $v\in T$, we have $|\widehat Q_v-Q_v|\le n^{-2/3}$,
 \item[\textup{(iii)}] $\displaystyle\sum_{v\in T}
 \big(Q_v-\E\widehat Q_v\big)_+\le R^{-3}$.
\end{enumerate}
\end{proposition}

\subsection{Proof of the main theorem}

We first assume Proposition~\ref{prop:step} and use it to complete
the colouring. We prove the proposition in Sections~\ref{sec:weights}
and~\ref{sec:random}.

\begin{proof}[Proof of Theorem~\ref{thm:main}]
Fix a graph satisfying the conclusion of Proposition~\ref{prop:step}
and a cover with lists of size $k$. Start with weights $1/k$.
Set
\[
 \lambda=4\log n,\qquad \Phi=\sum_{v\in T}e^{-\lambda Q_v}.
\]
Initially $\Phi\le n e^{-7\lambda/8}=n^{-5/2}$. As long as $\Phi$
does not increase, every $e^{-\lambda Q_v}\le n^{-5/2}$, so
$Q_v\ge5/8$. We show that whenever $T\ne\emptyset$ we can colour one
vertex without increasing $\Phi$. Set $M=\max_{v\in T}e^{-\lambda Q_v}$.

If $M\ge2\lambda R\Phi/n$, give a vertex attaining $M$ any colour
$z$ of positive weight in its list. Delete the list and set the
weights of all neighbours of $z$ in $H$ to zero. Each surviving list
loses at most one colour, and its conflict term can only decrease.
Thus its score drops by at most $R/n$, so the new potential satisfies
\[
 \Phi'\le e^{\lambda R/n}(\Phi-M)\le\Phi,
\]
since $e^{\lambda R/n}-1\le2\lambda R/n$.

Suppose now that $M<2\lambda R\Phi/n$. Apply Proposition~\ref{prop:step},
taking expectations over $Z$. By Taylor expansion and parts (ii) and (iii),
\begin{align*}
 \E\sum_{v\in T}e^{-\lambda\widehat Q_v}
 &\le\Phi+\lambda M\sum_{v\in T}(Q_v-\E\widehat Q_v)_+
       +O(\lambda^2 n^{-4/3})\Phi\\
 &\le\Phi+\lambda M R^{-3}+O(\lambda^2 n^{-4/3})\Phi
 =\Phi+o\left(\frac{\Phi}{nR}\right),
\end{align*}
where we used $\lambda^2=o(R)$. Deleting the chosen list saves more
than this error. Indeed, by (ii) and since $W_v\ge1/2$,
\[
 \E e^{-\lambda\widehat Q_u}
 \ge e^{-\lambda n^{-2/3}}\sum_{v\in T}\frac{W_v}{S}e^{-\lambda Q_v}
 \ge\frac{\Phi}{3S}\ge\frac{\Phi}{3nR},
\]
since $S\le kR\le nR$. By (i) we may choose the new weights so that
\[
 \E\Phi'\le \E\sum_{v\in T}e^{-\lambda\widehat Q_v}
               -\E e^{-\lambda\widehat Q_u}\le\Phi.
\]
Thus some choice of $Z$ works. Iterating gives an independent transversal,
proving the upper bound in Theorem~\ref{thm:main}.
\end{proof}

\medskip

\section{Updating the weights}\label{sec:weights}

We now turn to Proposition~\ref{prop:step}. We first study how a
general update affects the scores, then choose an update that
makes the expected losses small.

\subsection{The change in the scores}\label{sec:step}

Fix a graph $G$, a cover with lists of size $k$, a partial colouring
with $T\ne\emptyset$, and admissible weights with $Q_v\ge5/8$ for all
$v\in T$, so $S\ge |T|/2$. In this subsection all expectations are
over the choice of $Z$ with $\Pr(Z=z)=w_z/S$.

Write $b=p/(1-p)$. An \emph{adjustment} is a matrix $f$ obtained
from $A$ by changing some entries $A_{iz}$ to $-b$, only when
$\pi(i)$ and $\pi(z)$ are distinct and non-adjacent in $G$.
The column indexed by $z$ describes the update when we choose $z$.
We do not require $f$ to be symmetric. To keep the change in each
score small, we will use only a few nonzero entries per list in
each row and column. More precisely, we assume for now that for
every colour $i$ and vertex $v$,
\begin{equation}\label{eq:local}
 \max\big\{|\{z\in L(v):f_{iz}\ne0\}|,\,
           |\{z\in L(v):f_{zi}\ne0\}|\big\}\le 1+6R.
\end{equation}
When $Z=z$, we multiply $w_i$ by $1-f_{iz}$. This rules out the
neighbours of $z$ and gives a factor $1+b$ to the colours marked
for an increase. We normalise to keep the expected weight unchanged,
setting
\begin{equation}\label{eq:update}
 c_i=1-\E f_{iZ},\qquad Y_i=\frac{1-f_{iZ}}{c_i},\qquad y_i=w_iY_i.
\end{equation}
By the row bound in~\eqref{eq:local},
\[
 \E|f_{iZ}|=O\left(\frac{|T|R^2}{nS}\right)=O(R^2/n),
 \qquad c_i=1+O(R^2/n).
\]
In particular $Y_i$ is bounded, nonnegative and has mean one.

For every $v\in T$, including $u=\pi(Z)$, set
\begin{equation}\label{eq:provisional}
 \widehat Q_v=\sum_{i\in L(v)}
 \left(q(y_i)-\frac{k}{8n}\sum_{j\in N_H(i)\setminus L(u)}y_i y_j\right).
\end{equation}
The first lemma bounds the effect of an update on each individual
score and shows that the weights can be made admissible.

\begin{lemma}\label{lem:variation}
Let $f$ be an adjustment satisfying~\eqref{eq:local} and let $y_i$
and $\widehat Q_v$ be given by~\eqref{eq:update} and
\eqref{eq:provisional}. For every possible choice $Z=z$,
\begin{enumerate}
 \item[\textup{(i)}] deleting $L(u)$ and setting every weight $y_i>R/n$
 to zero gives admissible weights with
 $Q'_v\ge\widehat Q_v$ for every $v\in T\setminus\{u\}$,
 \item[\textup{(ii)}] $|\widehat Q_v-Q_v|\le n^{-2/3}$ for every $v\in T$.
\end{enumerate}
\end{lemma}

\begin{proof}
The new weights vanish on neighbours of $Z$ and on colours whose
old weights were zero. Since $q(t)<0$ for $t>R/n$, setting any weight
$y_i>R/n$ to zero can only increase the scores of the surviving lists.
This proves (i).

To prove (ii), note that
\[
 q(y_i)-q(w_i)=(Y_i-1)q(w_i)-\frac{w_iY_i\log Y_i}{\log(kR/n)},
\]
with $0\log0=0$. Since $|Y_i\log Y_i|=O(|Y_i-1|)$ and
$|Y_i-1|=O(|f_{iZ}|+R^2/n)$, the column bound in~\eqref{eq:local} gives
\[
 \sum_{i\in L(v)}\big(|y_i-w_i|+|q(y_i)-q(w_i)|\big)
 =O\left(\frac Rn\left(R+\frac{kR^2}{n}\right)\right)=O(R^3/n).
\]
For a matching between two lists, the sum of the products of the
endpoint weights therefore changes by $O(R^4/n^2)$, since all weights
are $O(R/n)$ and each endpoint occurs at most once. Omitting the
matching to $L(u)$ costs at most $O(R^2/n)$. Thus
\[
 |\widehat Q_v-Q_v|=O(R^3/n+R^4/n+R^2/n)\le n^{-2/3}.\qedhere
\]
\end{proof}

We now turn to the expected loss in a score. Two conflicting colours
can both be ruled out by the same choice of $Z$. The resulting
positive correlation can increase their expected product. The next
lemma compares this effect with the gain from deleting $L(u)$.

Given an adjustment $f$, write
\begin{equation}\label{eq:h}
 h_{iz}=\sum_j A_{ij}w_j f_{jz}-\frac16.
\end{equation}

\begin{lemma}\label{lem:loss}
For any adjustment $f$ satisfying~\eqref{eq:local}, the scores
in~\eqref{eq:provisional} satisfy, with expectation over $Z$,
for every $v\in T$,
\[
 Q_v-\E\widehat Q_v\le\frac{k}{8nS}
 \sum_{i\in L(v),\,z}w_iw_z f_{iz} h_{iz}.
\]
\end{lemma}

\begin{proof}
We first estimate the loss of entropy. Since $\E Y_i=1$ and
$Y_i\log Y_i\le Y_i(Y_i-1)$,
\begin{align*}
 q(w_i)-\E q(y_i)
 &=\frac{w_i\E(Y_i\log Y_i)}{\log(kR/n)}
 \le\frac{w_i\E f_{iZ}^2}{c_i^2\log(kR/n)}\\
 &\le\frac{kw_i}{48n}\E|f_{iZ}|
 =\frac{kw_i}{48n}\big(2\E A_{iZ}-\E f_{iZ}\big).
\end{align*}
For the first inequality we used
$\E[Y_i(Y_i-1)]=\operatorname{Var}(f_{iZ})/c_i^2$.
For the second, $f_{iz}^2\le(1+b)|f_{iz}|$, $c_i=1+o(1)$ and
$k\log(kR/n)/(8n)\sim 100(1+b)/8$. The final identity follows from
$|f_{iz}|=2A_{iz}-f_{iz}$.

Now take $ij\in E(H)$. Since the entries of $f$ are bounded,
$\E|f_{iZ}f_{jZ}|=O(R^2/n)$ by the row bound in~\eqref{eq:local}.
Thus
\[
 \E(Y_iY_j)-1
 =\frac{\E(f_{iZ}f_{jZ})-\E f_{iZ}\,\E f_{jZ}}{c_ic_j}
 =\E(f_{iZ}f_{jZ})+O(R^4/n^2).
\]
The error is $o(1/S)$ since $S\le nR$. When $u=\pi(j)$, we have
$f_{jZ}=0$ and $f_{iZ}=\ind_{\{Z=j\}}$ by the matching property
and the restriction on where increases are allowed. Hence
\[
 \E\big[Y_iY_j\ind_{\{u=\pi(j)\}}\big]
 =\frac{W_{\pi(j)}-w_j}{Sc_ic_j}\ge\frac{1/2-o(1)}S.
\]
It follows that
\[
 \E\big[Y_iY_j\ind_{\{u\ne\pi(j)\}}\big]-1
 \le\E(f_{iZ}f_{jZ})-\frac1{3S}.
\]
Multiply by $kw_iw_j/(8n)$ and sum over $j\in N_H(i)$.
The term $-kw_i\E A_{iZ}/(24n)$ cancels the first term in the entropy
bound. For each $i$, the remaining terms sum to
$kw_i\E[f_{iZ}h_{iZ}]/(8n)$, as required.
\end{proof}

\subsection{Choosing the adjustment}\label{sec:adjustment}

By Lemma~\ref{lem:variation}, any adjustment satisfying~\eqref{eq:local}
gives the first two parts of Proposition~\ref{prop:step}. It remains
to choose the adjustment so that the bound in Lemma~\ref{lem:loss},
summed over any collection of lists, is small. To do this, we will use
the non-edges of $G$ to balance the contributions from its edges.

For distinct vertices $u,v$ define
\[
 \sigma_{uv}=\begin{cases}1&\text{if }uv\in E(G),\\
                          -b&\text{if }uv\notin E(G).
           \end{cases}
\]
Recall that $b=p/(1-p)$, so these signs have mean zero in $G(n,p)$.
Also, for each pair of colours $i,z$ set
\[
 C_{iz}=\sum_j w_j A_{ij}A_{jz}.
\]
This is the total weight of their common neighbours in the cover.
Since $f\le A$ entrywise, \eqref{eq:h} implies
$h_{iz}\le C_{iz}-1/6$ for every adjustment $f$.

\begin{lemma}\label{lem:minimisation}
Let $H$ be a cover of a graph $G$ on $[n]$ with at most $k$ colours
per list, and let $w_i\in[0,R/n]$ be weights on the colours.
There is an adjustment $f$ such that
\begin{enumerate}
 \item[\textup{(i)}] $f$ satisfies~\eqref{eq:local},
 \item[\textup{(ii)}] for every pair of colours $i,z$ with $\pi(i)\ne\pi(z)$,
 \[
 w_i f_{iz}h_{iz}\le w_i\sigma_{\pi(i)\pi(z)}(h_{iz})_+.
 \]
\end{enumerate}
\end{lemma}

\begin{proof}
Fix any colour $z$, possibly of weight zero. The quantity $h_{iz}$
does not involve $f_{iz}$, but changing $f_{iz}$ affects $h_{jz}$
at all neighbours $j$ of $i$. We can make all the choices consistent
because $A$ is symmetric. Among all allowed columns, choose one
minimising
\[
 \frac12\sum_{i,j}A_{ij}w_iw_j f_{iz}f_{jz}
             -\frac16\sum_i w_i f_{iz}.
\]
For $w_i=0$ we fix $f_{iz}=A_{iz}$. In every other row we allow
both choices, $0$ and $-b$, on non-edges between distinct vertices.
We do not yet impose~\eqref{eq:local}.

Since $A_{ii}=0$, the objective is affine
in $f_{iz}$ with coefficient $w_i h_{iz}$. Thus if $w_i>0$ and
$\pi(i),\pi(z)$ are distinct and non-adjacent, we have
\[
 f_{iz}h_{iz}=\min\{0,-bh_{iz}\}=-b(h_{iz})_+.
\]
In particular $f_{iz}=-b$ requires $h_{iz}\ge0$, so
$C_{iz}\ge1/6$. By the matching property,
\[
 \sum_{i\in L(v)} C_{iz}
 =\sum_j w_j A_{jz}\sum_{i\in L(v)}A_{ij}\le R.
\]
There are at most $6R$ entries equal to $-b$ per list in each column
and, by symmetry of $C$, also per list in each row. The matching
property of $A$ now gives (i).

For (ii), the displayed equality gives the bound on non-edges
when $w_i>0$, and for $w_i=0$ both sides vanish. On edges of $G$
we have $\sigma_{\pi(i)\pi(z)}=1$ and $f_{iz}=A_{iz}\in\{0,1\}$,
so (ii) holds there as well.
\end{proof}

We next split $(h_{iz})_+$ among the common neighbours of $i$ and
$z$ in proportion to their weights. Set
\begin{equation}\label{eq:g}
 g_{iz}=\frac{(h_{iz})_+}{\max\{C_{iz},1/6\}}.
\end{equation}
Since $h_{iz}\le C_{iz}-1/6$, we have $g_{iz}\in[0,1]$ and
$(h_{iz})_+=C_{iz}g_{iz}$, including when $C_{iz}=0$.
Each neighbourhood $N_H(j)$ meets each list at most once.
The following lemma bounds the resulting sums over such sets.
We prove it in Section~\ref{sec:random}.

\begin{lemma}\label{lem:uniform}
With high probability over the choice of $G=G(n,p)$, the following
holds simultaneously for every cover $H$ of $G$ with at most $k$ colours per list,
all weights $w_i\in[0,R/n]$, and every adjustment $f$
satisfying~\eqref{eq:local}. Let $g_{iz}$ be given by~\eqref{eq:g}.
For every set $U$ of colours meeting each list at most once and
every $J\subseteq U$,
\begin{equation}\label{eq:uniform}
 \sum_{\substack{i\in J,\,z\in U\\i\ne z}}
 \sigma_{\pi(i)\pi(z)}w_iw_z g_{iz}\le R^{-3}.
\end{equation}
\end{lemma}

\subsection{Proof of Proposition~\ref{prop:step}}\label{sec:complete-step}
We can now put the bounds (Lemmas~\ref{lem:variation}-~\ref{lem:uniform}) together to prove the one step Proposition~\ref{prop:step}.

\begin{proof}[Proof of Proposition~\ref{prop:step}]
Fix a graph satisfying the conclusion of Lemma~\ref{lem:uniform}
and consider any cover, partial colouring and weights as in
Proposition~\ref{prop:step}. Choose an adjustment $f$ given by
Lemma~\ref{lem:minimisation}.
By part (i) of that lemma and Lemma~\ref{lem:variation}, the first
two parts of Proposition~\ref{prop:step} hold.
Let $I$ be the union of the lists with $Q_v>\E\widehat Q_v$, where
the expectation is over $Z$.
Since $f_{iz}=0$ when $\pi(i)=\pi(z)$, Lemma~\ref{lem:loss},
Lemma~\ref{lem:minimisation}(ii) and $(h_{iz})_+=C_{iz}g_{iz}$ give
\begin{align*}
 \sum_{v\in T}(Q_v-\E\widehat Q_v)_+
 &\le\frac{k}{8nS}\sum_{i\in I,\,z}w_iw_z f_{iz} h_{iz}\\
 &\le\frac{k}{8nS}\sum_j w_j
 \sum_{\substack{i\in I\cap N_H(j),\,z\in N_H(j)\\i\ne z}}
 \sigma_{\pi(i)\pi(z)}w_iw_z g_{iz}.
\end{align*}
By~\eqref{eq:uniform} with $U=N_H(j)$ and $J=I\cap U$, each inner
sum is at most $R^{-3}$. Since $\sum_{j\in V(H)}w_j=S$ and $k\le n$,
this proves (iii).
\end{proof}

\section{A uniform estimate for random graphs}\label{sec:random}

It remains to prove Lemma~\ref{lem:uniform}. The difficulty is that
$g_{iz}$ may depend on the whole graph. We approximate it using two
families of matrices independent of $G$, then recover the weights
in~\eqref{eq:uniform} by sampling rows and columns.

We identify any set $U$ of colours meeting each list at most once
with its image under $\pi$, and extend matrices on $U\times U$ by
zeros to $[n]\times[n]$.

\begin{lemma}\label{lem:samples}
There is a family $\mathcal B$ of at most $\exp(O(nR\log n))$
$n\times n$ matrices with entries in $\{0,1,-b\}$, depending only on
$n$ and $p$, with the following property. Suppose that
\begin{enumerate}
 \item[\textup{(i)}] $H$ is a cover of a graph $G$ on $[n]$ with at most
 $k$ colours per list,
 \item[\textup{(ii)}] $w_i\in[0,R/n]$ for every colour $i$, and $f$ is an
 adjustment satisfying~\eqref{eq:local},
 \item[\textup{(iii)}] $U$ is a set of colours meeting each list at most once.
\end{enumerate}
Then for fixed $H,(w_i),f,U$, there is a distribution on $\mathcal B$
such that a matrix $B$ drawn from it satisfies
\begin{equation}\label{eq:sample}
 R\E B_{iz}=h_{iz}+1/6,\qquad R\E[(B_{iz})_+]=C_{iz}
 \qquad(i,z\in U).
\end{equation}
\end{lemma}

\begin{proof}
Fix $H,(w_i),f,U$ and choose $r$ uniformly from $[n]$.
Retain each colour $j\in L(r)$
independently with probability $nw_j/R$. For $i,z\in U$, set $B_{iz}=f_{jz}$
if $i$ has a retained neighbour $j$ in $L(r)$, and $B_{iz}=0$
otherwise. By the matching property, there is at most one such $j$.
Each colour $j$ is retained with probability $w_j/R$,
and $(f_{jz})_+=A_{jz}$, so~\eqref{eq:sample} follows.

To count the possible matrices, label the colours of $L(r)$ by
distinct elements of $[n]$. Record $U$ and, for each $i\in U$, the
label of its retained neighbour (or $0$ if none exists). For each
$z\in U$, record the labels of the at most $1+6R$ colours
$j\in L(r)$ with $f_{jz}\ne0$, together with their entries $1$ or $-b$.
These records determine $B$, and there are at most
$\exp(O(nR\log n))$ possible records. Taking all matrices given
by these records gives the required family $\mathcal B$.
\end{proof}

\begin{samepage}
We use sample averages of matrices in $\mathcal B$ to
approximate the coefficients in~\eqref{eq:uniform}.

\begin{lemma}\label{lem:approximation}
There is a family $\mathcal D$ of at most $\exp(O(n^{3/2}R\log n))$
$n\times n$ matrices with entries in $[0,1]$, depending only on $n$
and $p$, with the following property. For every choice of
$H,(w_i),f,U$ satisfying (i)--(iii) of Lemma~\ref{lem:samples},
some $D\in\mathcal D$ satisfies
\[
 \sum_{i,z\in[n]}|D_{iz}-g_{iz}|=o(n^2/R^5),
\]
where $g$ is extended by zeros outside $U\times U$.
\end{lemma}
\end{samepage}

\begin{proof}
Fix $H,(w_i),f,U$ and take $\lceil\sqrt n\rceil$ independent samples
of $B$ from Lemma~\ref{lem:samples}. On $[n]\times[n]$, let $\widetilde h_{iz}+1/6$
and $\widetilde C_{iz}$ be $R$ times the sample averages of $B_{iz}$
and $(B_{iz})_+$, respectively, and define $\widetilde g$
by~\eqref{eq:g}. Since $B_{iz}\le(B_{iz})_+$, we have
$\widetilde h_{iz}\le\widetilde C_{iz}-1/6$, so
$0\le\widetilde g_{iz}\le1$. The denominators in~\eqref{eq:g}
are at least $1/6$, and hence
\[
 |\widetilde g_{iz}-g_{iz}|
 \le6\big(|\widetilde h_{iz}-h_{iz}|+|\widetilde C_{iz}-C_{iz}|\big)
 \qquad(i,z\in U).
\]
By~\eqref{eq:sample}, $\widetilde h_{iz}$ and $\widetilde C_{iz}$
are unbiased estimates on $U\times U$ with standard deviation $O(R/n^{1/4})$,
since the entries of $B$ are bounded. Outside $U\times U$ all sampled
entries are zero, so $\widetilde g$ is zero there as well. Thus some
choice of the samples satisfies
\[
 \sum_{i,z\in[n]}|\widetilde g_{iz}-g_{iz}|
 =O(n^{7/4}R)=o(n^2/R^5).
\]
Take $\mathcal D$ to consist of all matrices $\widetilde g$ obtained
in this way from $\lceil\sqrt n\rceil$ matrices in $\mathcal B$.
Their entries lie in $[0,1]$, and
\[
 |\mathcal D|\le |\mathcal B|^{\lceil\sqrt n\rceil}
 =\exp(O(n^{3/2}R\log n)).\qedhere
\]
\end{proof}

The family in Lemma~\ref{lem:approximation} is small enough for a
union bound, which gives the required estimate. Finally we finish with the proof of Lemma~\ref{lem:uniform}.

\begin{proof}[Proof of Lemma~\ref{lem:uniform}]
Let $\mathcal D$ be given by Lemma~\ref{lem:approximation}. For each
fixed $D\in\mathcal D$ and $X,Y\subseteq[n]$, Hoeffding's inequality
applied to the randomness of $G$ gives
\[
 \Pr\left(\sum_{\substack{i\in X,\,z\in Y\\i\ne z}}\sigma_{iz}D_{iz}>
               \frac{n^2}{2R^5}\right)
 \le \exp\big(-\Omega(n^2/R^{10})\big).
\]
Indeed, grouping the two orientations of each pair, the sum has
independent, bounded and centred signs with coefficients at most two.
Since $4^n|\mathcal D|=\exp(O(n^{3/2}R\log n))$ and
$n^{3/2}R\log n=o(n^2/R^{10})$, with high probability all these
sums are at most $n^2/(2R^5)$.

Fix a graph satisfying all these bounds and any cover, weights,
adjustment and $U$ satisfying (i)--(iii) of Lemma~\ref{lem:samples},
and take $D$ given by
Lemma~\ref{lem:approximation}. Since
$|\sigma_{iz}|\le\max\{1,b\}$, replacing $D_{iz}$ by $g_{iz}$
changes any such sum by $o(n^2/R^5)$. Hence for all $X,Y\subseteq U$,
\[
 \sum_{\substack{i\in X,\,z\in Y\\i\ne z}}
 \sigma_{\pi(i)\pi(z)}g_{iz}\le\frac{n^2}{R^5}.
\]
For any $J\subseteq U$, choose random subsets $X\subseteq J$ and
$Y\subseteq U$ by retaining each colour $i$ with probability $nw_i/R$,
with all choices independent. Taking expectations over $X$ and $Y$
and multiplying by $(R/n)^2$ gives~\eqref{eq:uniform}.
\end{proof}

This completes the proof of Proposition~\ref{prop:step} and hence of
Theorem~\ref{thm:main}.

\medskip
\section*{AI Usage}
The authors used OpenAI's ChatGPT to assist in developing
and simplifying the proof and preparing the manuscript.
The authors have carefully checked the mathematical
arguments and take full responsibility for the content
and correctness of the paper.

\end{document}